\documentclass[12pt,a4paper]{amsart}
\usepackage{amsmath, amssymb, amsfonts, amsthm}
\usepackage{graphicx}
\usepackage{color}
\usepackage[colorlinks=true]{hyperref}
\hypersetup{urlcolor=blue, citecolor=blue, draft=false}
\usepackage{subfigure}

\allowdisplaybreaks
\usepackage{amsmath,amssymb,amsthm,amsfonts,mathrsfs,enumerate,sansmath,mathtools,}

\newtheorem{theorem}{Theorem}[section]

\newtheorem{corollary}{Corollary}[section]
\theoremstyle{remark}

\theoremstyle{remark}\newtheorem{remark}{Remark}[section]

\begin{document}

\begin{center}
{\bf \large SIMPLE SUFFICIENT CONDITIONS FOR THE UNIFORM STARLIKENESS OF HARMONIC MAPPINGS}\\

\medskip
\bigskip
JUGAL KISHORE PRAJAPAT\\
Department of Mathematics, Central University of Rajasthan, \\
Bandarsindri-305817, Kishangarh, Rajasthan, India\\

Email: jkprajapat@curaj.ac.in
\end{center}

\vspace{0.5cm}
\noindent
{\bf Abstract:} We establish sufficient conditions for uniform starlikeness of planar harmonic mappings. A criterion and a sector condition are obtained, followed by applications of differential subordination. We prove a coefficient condition that ensures uniform starlikeness and obtain sharp growth estimates. We also determine sufficient radii for convex and starlike harmonic mappings and obtain applications involving Gaussian hypergeometric functions and terminating hypergeometric series.



\section{Introduction}

For analytic univalent functions, starlikeness is hereditary with respect to concentric subdisks. i.e., if $f(\mathbb{D})$ is starlike with respect to the origin, where
$\mathbb{D}=\{z\in\mathbb{C}:|z|<1\}$, then the same property holds for $f(\mathbb{D}_r)$ whenever $0<r<1$, with
$\mathbb{D}_r=\{z\in\mathbb{C}:|z|<r\}$.
This hereditary property may fail for univalent harmonic mappings. Such a distinction leads to the study of fully starlike harmonic mappings and their subclass of uniformly starlike mappings.

Uniform starlikeness imposes a geometric condition involving circular arcs centered at arbitrary points of the unit disk, rather than only circles centered at the origin. The main objective of this article is to investigate this property for harmonic mappings defined in $\mathbb{D}$.

Let $\mathcal{H}$ denote the class of complex-valued harmonic mappings $f=h+\overline{g}$ in $\mathbb{D}$, where $h$ and $g$ are analytic in $\mathbb{D}$, subject to the normalization
\begin{equation}\label{intro1}
f(z)=h(z)+\overline{g(z)}
=z+\sum_{n=2}^{\infty}a_nz^n
+\sum_{n=1}^{\infty}\overline{b_nz^n}.
\end{equation}
By Lewy's theorem, the mapping $f=h+\overline{g}\,$ is locally univalent when its Jacobian
$J_{f}(z)=|h'(z)|^2-|g'(z)|^2 \,$
is nonzero throughout $\mathbb{D}$. Moreover, $f$ is {\it sense-preserving} if and only if $J_f(z)>0$, or equivalently, its analytic dilatation $\omega(z)=g'(z)/h'(z)$ satisfies
$|\omega(z)|<1$ in $\mathbb{D}$. Let $\mathcal{A}=\{f=h+\overline{g}: \, g\equiv 0\}$. We write $\mathcal{S}_H$ for the family of sense-preserving univalent harmonic mappings of the form \eqref{intro1}, and set
$\,\mathcal{S}_H^0=\{f\in\mathcal{S}_H:g'(0)=0\}.$
It is well known that $\mathcal{S}_H^0$ is compact, while $\mathcal{S}_H$ is a normal family that is not compact (see \cite{clunie,duren}).

Among the geometric subclasses of $\mathcal{S}_H$, we consider
$$\mathcal{S}_H^*=\{f\in\mathcal{S}_H:
f(\mathbb{D})\text{ is starlike with respect to the origin}\}$$
and
$$\mathcal{K}_H=\{f\in\mathcal{S}_H:
f(\mathbb{D})\,\text{is convex}\}. \qquad \qquad \qquad \qquad \qquad $$
Their corresponding analytic subclasses are denoted by $\mathcal{S}^*$ and $\mathcal{K}$, respectively.

A mapping $f\in\mathcal{S}_H$ is called
\emph{fully starlike} if $f(\mathbb{D}_r)$ is starlike with respect to the origin for each $r\in(0,1)$. The family of all such mappings is denoted by $\mathcal{FS}_H^*$.
An example illustrating the distinction between starlikeness and full starlikeness is the harmonic half-plane mapping
\begin{equation*}
L(z)=\text{Re}\left(\frac{z}{1-z}\right)
+i\,\text{Im}\left(
\frac{z}{(1-z)^2}\right), \qquad z\in\mathbb{D}.
\end{equation*}
Although $L$ is sense-preserving and univalent, and maps $\mathbb{D}$ onto a half-plane, the images $L(\mathbb{D}_r)$ are starlike with respect to the origin only for
$\,0<r\leq\sqrt{(7\sqrt{7}-17)/2}$
(see \cite{nagpal}). Thus, starlikeness of the image of the entire unit disk does not, in general, guarantee full starlikeness for harmonic mappings.

To impose a stronger form of starlikeness, Ponnusamy et al. \cite{prajapat} introduced the class of \emph{uniformly starlike harmonic mappings}. A function $f\in\mathcal{S}_H$ is said to be uniformly starlike in $\mathbb{D}$ if for every circular arc contained in $\mathbb{D}$ with center $\zeta\in\mathbb{D}$, its image under $f$ is starlike with respect to $f(\zeta)$. For a harmonic mapping $f=h+\overline{g}$, this requirement is equivalent to
\begin{equation}\label{uniform-star}
\text{Re}\left\{
\frac{(z-\zeta)h'(z)
-\overline{(z-\zeta)g'(z)}}
{h(z)-h(\zeta)+\overline{g(z)-g(\zeta)}}
\right\}\geq 0   
\end{equation}
for every pair of distinct points $z,\zeta\in\mathbb{D}$.
We denote the class of uniformly starlike harmonic mappings by $\mathcal{US}_H^*$.

When $g\equiv 0$, the above condition \eqref{uniform-star} coincides with Goodman's characterization of uniformly starlike analytic functions \cite{goodman1}. We denote the class of uniformly starlike analytic functions by $\mathcal{UST}.$ Simple examples belonging to $\mathcal{US}_H^*$ are provided by the normalized sense-preserving affine harmonic mappings $\,f(z)=z+\overline{\beta z},\;|\beta|<1$. Further developments concerning uniformly starlike analytic functions can be found in
\cite{goodman1,ronning}.

There exist fully starlike functions that are not uniformly starlike. For example, consider
$$f(z)=z+\frac{49}{100}z^2.$$
This polynomial is fully starlike in $\mathbb{D}$. On the other hand, Goodman \cite[p. 367]{goodman1} stated, without proof, a sharp characterization $f_A(z)=z+Az^2\in\mathcal{UST}\,$ iff $\,|A|\leq \sqrt3/4,$ which was subsequently proved by Wiśniowska-Wajnryb \cite[Theorem 5]{wisni1}. Since $\,49/100>\sqrt3/4,$ the function $f$ is not uniformly starlike. Therefore, the inclusion $\,\mathcal{US}_H^*\subsetneq\mathcal{FS}_H^*$ is strict.

The foundational work of Ponnusamy et al. \cite{prajapat} provided analytic characterizations and coefficient conditions for uniformly starlike harmonic mappings. Subsequently, Ponnusamy et al. \cite{ponnu} examined additional geometric aspects of these mappings. Related contributions have also been made by Ghosh and Vasudevarao \cite{ghosh}, Gangania \cite{gangania}, and Ghaleb and Ng \cite{ghaleb}. These investigations provide the background for the present study.

We next recall the Gaussian hypergeometric function, which will be used in our subsequent results. For complex parameters $a,b$ and $c$, where $c\notin\{0,-1,-2,\cdots\}$, the function
$_2F_1(a,b;c;z)$ is represented by the power series
\begin{equation}\label{hyper}
 _{2}F_{1}(a,b;c;z)
 =\displaystyle{\sum_{n=0}^{\infty}}
 \dfrac{(a)_{n}(b)_n}{(c)_{n}}
 \dfrac{z^{n}}{n!},
\end{equation}
where $(\alpha)_n$ is the Pochhammer symbol defined by $(\alpha)_0=1$ and $(\alpha)_n=\alpha(\alpha+1)\cdots(\alpha+n-1)$ for $n\geq 1$.
The series in \eqref{hyper} is absolutely convergent for $|z|<1$. (see \cite{temme}).

We also recall the notion of subordination for analytic functions. Let $f$ and $g$ be analytic in $\mathbb{D}$. We say that $f$ is subordinate to $g$, written as $f\prec g$, if there exists an analytic function
$\omega:\mathbb{D}\to\mathbb{D}$ with $\omega(0)=0$ such that $f(z)=g(\omega(z))$ for all $z\in\mathbb{D}$. When $g$ is univalent, subordination admits the geometric interpretation
$$f\prec g\Longleftrightarrow
\left[f(0)=g(0)\;\text{and}\;
f(\mathbb{D})\subset g(\mathbb{D})\right].$$
For $0\leq\alpha<1$, we write $f\in\mathcal K(\alpha)$ if $f\in\mathcal{A}$ and
$$\text{Re}\left(
1+\frac{zf''(z)}{f'(z)}
\right)>\alpha,\qquad z\in\mathbb{D}.$$
In particular, $\mathcal{K}(0)=\mathcal{K}$.

\medskip
For the proofs of several results, we shall use the following lemma due to Suffridge \cite{suff}.

\medskip
\noindent
{\bf Lemma A.}
Let $h$ be starlike in $\mathbb{D}$ with $h(0)=0$, and suppose that $\,p(z)=a+a_nz^n+a_{n+1}z^{n+1}+\cdots$
is analytic in $\mathbb{D}$, where $n\geq 1$.
If $\,zp'(z)\prec h(z)$, then
$$p(z)\prec q(z)
=a+\frac{1}{n}\int_0^z\frac{h(t)}{t}\,dt.$$
Furthermore, $q$ is convex in $\mathbb{D}$ and is the best dominant.

\section{Main Results}

We first establish the following simple criterion for uniform starlikeness.

\begin{theorem}\label{th2}
Let $f=h+\overline g \in \mathcal{H}$ be a
sense-preserving harmonic mapping in $\mathbb{D}$.
Suppose that
$$\text{Re}\left\{
\frac{h'(z)-\lambda\overline{g'(z)}}
{h'(w)+\lambda\overline{g'(w)}}
\right\}\geq 0$$
for every $z,w\in\mathbb{D}$ and every
$\lambda\in\partial\mathbb{D}$.
Then $f$ is uniformly starlike in $\mathbb{D}$.

\begin{proof}
Let $z,\zeta\in\mathbb{D}$,
and put $u=z-\zeta, \;\lambda=\overline u/u$. For $t\in[0,1]$, define
$$A_{\lambda}(z)=h'(z)-
\lambda\overline{g'(z)} \qquad \qquad \qquad$$
and
$$B_{\lambda}(t,z)=h'(\zeta+tu)+
\lambda\overline{g'(\zeta+tu)}.$$
Since $f$ is sense-preserving, we have $A_{\lambda}(z)\ne0$ and $B_{\lambda}(t,z)\ne0$ for all $t\in[0,1]$.

Since $\mathbb{D}$ is convex,
$\zeta+tu\in\mathbb{D}$ for every
$t\in[0,1]$. By the hypothesis
$$\text{Re}
\left\{\frac{A_{\lambda}(z)}{B_{\lambda}(t,z)}\right\}
=\frac{|A_{\lambda}(z)|^2}
{|B_{\lambda}(t,z)|^2}
\text{Re}
\left\{\frac{B_{\lambda}(t,z)}{A_{\lambda}(z)} \right\} \geq 0.$$
Hence
$$\text{Re}
\left\{\frac{B_{\lambda}(t,z)}{A_{\lambda}(z)} \right\} \geq0, \qquad 0\leq t\leq1.$$
In particular, at $t=1$,
$$\text{Re}
\frac{B_{\lambda}(1,z)}{A_{\lambda}(z)}=
\frac{|h'(z)|^2-|g'(z)|^2}
{|A_{\lambda}(z)|^2}=
\frac{J_f(z)}{|A_{\lambda}(z)|^2}>0.$$
Therefore, the function $\,t \to \text{Re}
\left(B_{\lambda}(t,z)/A_{\lambda}(z) \right)$ is continuous and nonnegative on
$[0,1]$, and is strictly positive at
$t=1$. Hence 
$$\text{Re}\left\{
\frac{1}{A_{\lambda}(z)}
\int_0^1 B_{\lambda}(t,z)\,dt
\right\}=
\int_0^1
\text{Re}
\frac{B_{\lambda}(t,z)}
{A_{\lambda}(z)}\,dt>0.$$
Therefore $\,\int_0^1 B_{\lambda}(t,z)\,dt\ne0.$

On the other hand, integration along
the line segment joining $\zeta$ to
$z$ gives
\begin{eqnarray*}
f(z)-f(\zeta)
&=&u\int_0^1h'(\zeta+tu)\,dt
+\overline u\int_0^1
\overline{g'(\zeta+tu)}\,dt\\
&=&u\int_0^1B_{\lambda}(t,z)\,dt \neq 0.
\end{eqnarray*}
Hence $f$ is univalent in $\mathbb{D}$. Moreover
\begin{eqnarray*}
\text{Re}\left\{\frac{(z-\zeta)h'(z)
-\overline{(z-\zeta)g'(z)}}
{f(z)-f(\zeta)}
\right\} &=& \text{Re}\left\{
\frac{A_{\lambda}(z)}
{\displaystyle\int_0^1
B_{\lambda}(t,z)\,dt}
\right\}\\
&= & \frac{|A_{\lambda}(z)|^2}
{\left|\displaystyle\int_0^1
B_{\lambda}(t,z)\,dt\right|^2}
\text{Re}\left\{
\frac{1}{A_{\lambda}(z)}
\int_0^1B_{\lambda}(t,z)\,dt
\right\}>0.    
\end{eqnarray*}
Thus $f$ is uniformly starlike in $\mathbb{D}$.
\end{proof}
\end{theorem}

\begin{remark}
Taking $g \equiv 0$ in Theorem \ref{th2}, we obtain \cite[Theorem 4]{merkes}.    
\end{remark}

We obtain another sufficient condition.

\begin{theorem}\label{th3}
Let $f=h+\overline g \in \mathcal{H}$, and suppose that
\begin{equation}\label{arg}
\left|\text{Arg}
\left(h'(z)+\lambda\overline{g'(z)}\right)
\right|\leq\frac{\pi}{4}
\end{equation}
for every $z\in\mathbb{D}$ and every $|\lambda|=1$. Then $f$ is sense-preserving and uniformly starlike in $\mathbb{D}$. 

\begin{proof}
The set $\,\{h'(z)+\lambda\overline{g'(z)}:
|\lambda|=1 \}$ describes a circle centered at $h'(z)$ with radius
$|g'(z)|$. By \eqref{arg}, this circle is contained in the sector $\,\left\{w\ne0:
|\text{Arg} \;w|\leq \pi/4\right\}.$ The closed disk bounded by the circle is also contained in it. In particular,
$\text{Re}\,h'(z)>0$ and
$\text{Re}\,h'(z)\geq|\text{Im}\,h'(z)|$.

The distance of $h'(z)$ to the nearest boundary line of the sector is $\,\dfrac{\text{Re}\,h'(z)-|\text{Im}\,h'(z)|}
{\sqrt{2}}\;$ (see Figure 1). Therefore
$$|g'(z)|\leq
\frac{\text{Re}\,h'(z)
-|\text{Im}\,h'(z)|}{\sqrt{2}}
<|h'(z)|.$$
 Thus, $f$ is locally univalent and sense-preserving in $\mathbb{D}$.

\begin{figure}[h]
\centering
\includegraphics[width=3in]{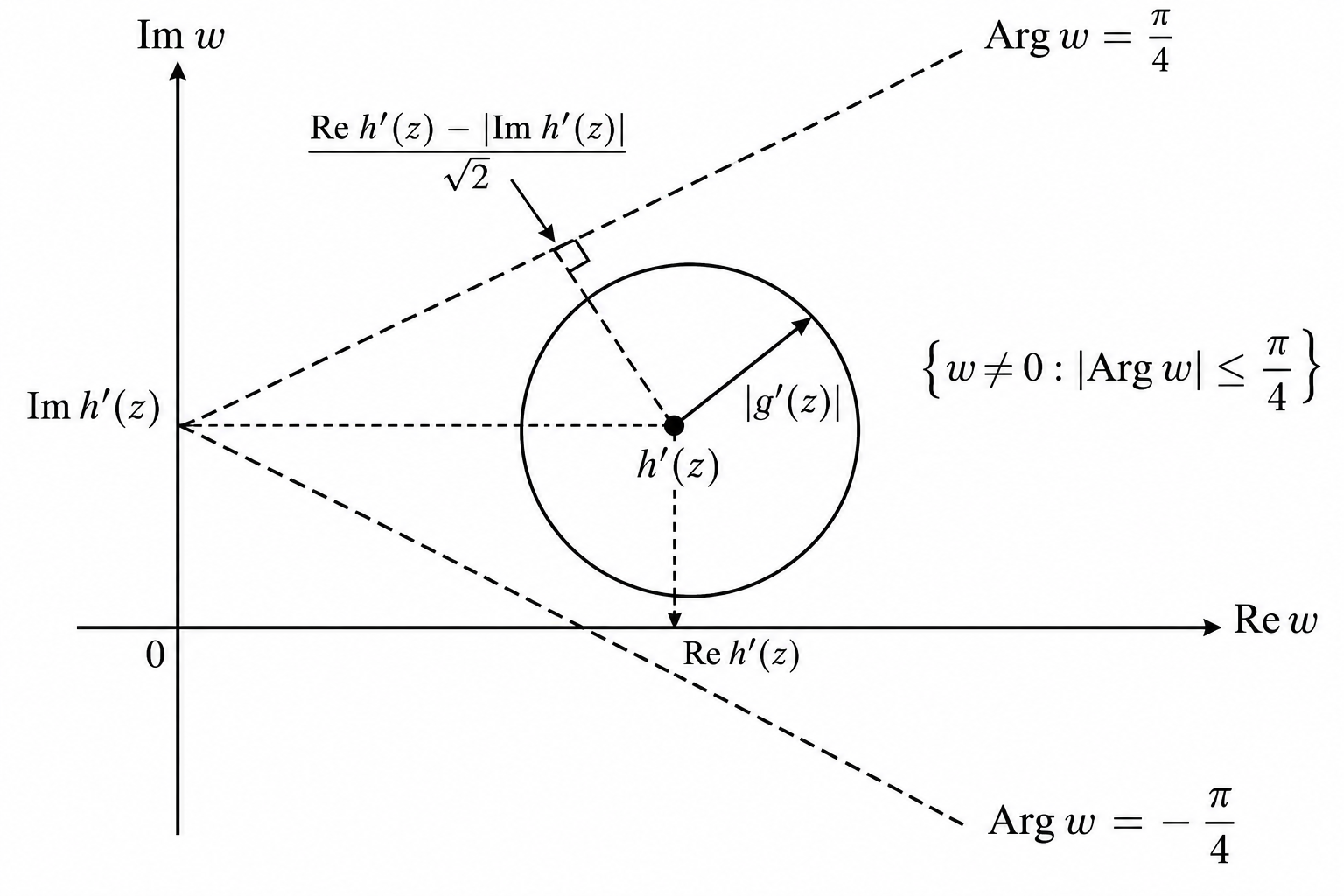}
\caption{The circle centered at $h'(z)$, with radius $|g'(z)|$, contained in the sector $\{w\ne0:|\text{Arg}w|\leq\pi/4\}$.}
\label{fig:sector}
\end{figure}

For arbitrary $z,w\in\mathbb{D}$ and
$|\lambda|=1$, we obtain
\begin{eqnarray*}
\left|\text{Arg}
\frac{h'(z)-\lambda\overline{g'(z)}}
{h'(w)+\lambda\overline{g'(w)}}
\right| &\leq &\left|\text{Arg}
\left(h'(z)-\lambda\overline{g'(z)}\right)
\right|+
\left|\text{Arg}
\left(h'(w)+\lambda\overline{g'(w)}\right)
\right|\\
&\leq & \frac{\pi}{2}.
\end{eqnarray*}
Therefore, the use of Theorem \ref{th2} implies that  $f$ is uniformly starlike in $\mathbb{D}$. This completes the proof.
\end{proof}
\end{theorem}

\begin{remark}

\noindent
(i) The sector condition in Theorem \ref{th3} is sufficient but not necessary for uniform starlikeness. To see this, consider the polynomial $f_A(z)=z+Az^2,\; A\in\mathbb{C},\; z\in\mathbb{D}.$ Since $g \equiv 0$, the hypothesis of Theorem \ref{th3} reduces to
$$|\text{Arg}(1+2Az)|\leq\frac{\pi}{4},\qquad z\in\mathbb{D},$$
which holds iff $\,|A|\leq 1/(2\sqrt{2}).$ However, $\,f_A\in\mathcal{UST}$ iff $\,|A|\leq\sqrt{3}/4.$ Since $\,1/(2\sqrt{2})<\sqrt{3}/4,$ the sector condition is not necessary.

\medskip
\noindent
(ii) Theorem \ref{th3} extends the sufficient condition for uniform starlikeness established by Wi\'sniowska-Wajnryb \cite[Theorem 2.2]{wisni} from analytic functions to harmonic mappings.
\end{remark}

\medskip
\noindent
{\bf Examples 2.1.}
Theorem \ref{th3} yields sufficient conditions for uniform starlikeness of several families of harmonic mappings. We illustrate its use through the following examples.
\begin{itemize}
\item[(i)]
Let $\,f(z)=z+az^2+\overline{bz^2},
\; a,b\in\mathbb{C}.$ Then for every $|\lambda|=1$ and $\,|a|+|b|\leq 1/2\sqrt{2}$, we have
$$\left|h'(z)+\lambda\overline{g'(z)}-1\right|\leq2(|a|+|b|)|z| <\frac{1}{\sqrt{2}}.$$
Hence
$$\left\{w\ne0:
\,|\text{Arg} \left(h'(z)+\lambda\overline{g'(z)} \right)|<\frac{\pi}{4}\right\}.$$
Therefore $\,f\in\mathcal{US}_H^{*0}\,$ whenever $\,|a|+|b|\leq 1/(2\sqrt{2}).$ 
\item[(ii)]
Let $\,f(z)=z+\dfrac{a}{2}z^2+
\overline{b(e^z-1-z)},
\; a,b\in\mathbb{C}.$ If $\,|a|+(e-1)|b|\leq 1/\sqrt{2}$, then for every $|\lambda|=1$,
\begin{eqnarray*}
\left|h'(z)+\lambda\overline{g'(z)}-1\right| &\leq & |a||z|+|b||e^z-1|\\
&\leq & |a||z|+|b|(e^{|z|}-1) <\frac{1}{\sqrt{2}}, \qquad z \in \mathbb{D}.
\end{eqnarray*}
As in part (i), this implies $\,f\in\mathcal{US}_H^{*0}\;$ if $\,|a|+(e-1)|b|\leq \dfrac{1}{\sqrt{2}}.$

\item[(iii)]
For $0<\rho<1$, consider
$$P_{\rho}(z)=
\sqrt{\frac{1+\rho z}{1-\rho z}},
\qquad z\in\mathbb{D},$$
where the square root is chosen so that
$P_\rho(0)=1$. Since $1-\rho^2|z|^2>0$, we have
\begin{eqnarray*}
|\text{Arg}P_\rho(z)|
&=& \frac{1}{2}\arctan\left(
\frac{2\rho|\text{Im}z|}
{1-\rho^2|z|^2}
\right)\\
&< & \frac{1}{2}\arctan
\left(\frac{2\rho}{1-\rho^2}\right)=\arctan\rho,
\qquad z\in\mathbb{D}.
\end{eqnarray*}

Now define
$$h_\rho(z)=\int_0^zP_\rho(t)\,dt,
\qquad g_{\rho,\lambda}(z)
=\lambda\int_0^z tP_\rho(t)\,dt,$$
and consider $\,f_{\rho,\lambda}(z)
=h_\rho(z)+\overline{g_{\rho,\lambda}(z)}.$ Now for an arbitrary $|\eta|=1$, we write
$$h_\rho'(z)
+\eta\overline{g_{\rho,\lambda}'(z)}=
P_\rho(z)(1+\xi), \qquad \xi=
\eta\frac{\overline{\lambda zP_\rho(z)}}
{P_\rho(z)}.$$
Then $\,|\xi|=|\lambda||z|<1$. Hence
\begin{eqnarray*}
\left|\text{Arg}
\left(h_\rho'(z)+
\eta\overline{g_{\rho,\lambda}'(z)}\right)
\right| &\leq &
|\text{Arg}P_\rho(z)|
+\arcsin(|\lambda||z|)\\
&<&\arctan\rho+\arcsin|\lambda|.
\end{eqnarray*}
Therefore, whenever $\,|\lambda|\leq
\sin\left(\dfrac{\pi}{4}-\arctan\rho\right)$ and $0<\rho<1$, we have
$$f_{\rho,\lambda}(z)
=\int_0^z\sqrt{\frac{1+\rho t}{1-\rho t}}\,dt
+\overline{\lambda\int_0^z
t\sqrt{\frac{1+\rho t}{1-\rho t}}\,dt}
\in\mathcal{US}_H^{*0}.$$
\end{itemize}

\bigskip
We now establish a sufficient condition for uniform starlikeness in terms of differential subordination and the complex dilatation.

\begin{theorem}\label{th4}
Let $f=h+\overline{g}\in\mathcal{H}$, and suppose that $\phi$ is analytic in $\mathbb{D}$, with $\phi(0)=1$, such that $\phi-1$ is convex. Assume that
$$1+\frac{zh''(z)}{h'(z)}\prec\phi(z)$$
and
$$\Theta_\phi:=\sup_{z\in\mathbb{D}}
\left|\text{Im}\int_0^z
\frac{\phi(t)-1}{t}\,dt\right|
<\frac{\pi}{4}.$$
If the dilatation $\omega=g'/h'$ satisfies
\begin{equation}
|\omega(z)|\le k\le
\sin\left(\frac{\pi}{4}-\Theta_\phi\right),
\qquad z\in\mathbb{D},
\end{equation}
then $f$ is sense-preserving, univalent, and uniformly starlike in $\mathbb{D}$. 
\end{theorem}

\begin{proof}
Let
$$L_\phi(z)=\int_0^z\frac{\phi(t)-1}{t}\,dt.$$
Since $\,z(\log h'(z))'\prec\phi(z)-1$ and $\phi-1$ is convex, Lemma A gives $\,\log h'(z)\prec L_\phi(z).$ Hence $\,|\arg h'(z)|<\Theta_\phi \,$ for every $z\in\mathbb{D}$.

For $|\lambda|=1$, we have
\begin{eqnarray*}
|\arg(h'(z)+\lambda g'(z))|
&\le & |\arg h'(z)| +|\arg(1+\lambda\omega(z))|\\
&\le & \Theta_\phi+\arcsin k \,\le \,\frac{\pi}{4}.
\end{eqnarray*}
Therefore, the required conclusions follow from Theorem \ref{th3}.
\end{proof}

Theorem \ref{th4} yields the following consequence.

\begin{corollary}\label{th5}
Let $f=h+\overline g \in \mathcal{H}$. Assume that
$$1+\frac{zh''(z)}{h'(z)}
\prec \frac{1+Az}{1+Bz}
\qquad (-1\le B<A\le1, \;z\in\mathbb{D}),$$
and
$$\Theta_{A,B}=
\begin{cases}
\displaystyle\frac{A-B}{|B|}\arcsin|B|,
&B \neq 0,\\
A,&B=0.
\end{cases} $$
If $\,\Theta_{A,B}<\pi/4,$ and the dilatation $\omega=g'/h'$ satisfies $\,\left|\omega(z)\right| \le \sin\left(\dfrac{\pi}{4}-\Theta_{A,B}\right),$ then $f$ is sense-preserving, univalent, and uniformly starlike in $\mathbb{D}$.

\begin{proof}
By the hypothesis
$$z(\log h')'
\prec \frac{(A-B)z}{1+Bz}.$$
The function on the right is convex and vanishes at zero. Using Lemma A, we obtain $\,\log h'(z)\prec L_{A,B}(z).$ Therefore $\,|\arg h'(z)|\le\Theta_{A,B}\,$ for every $z\in\mathbb{D}$.

For $|\lambda|=1$,
\begin{eqnarray*}
|\arg(h'(z)+\lambda g'(z))|
&\le & |\arg h'(z)|+\left|\arg(1+\lambda\omega(z))\right|\\
&\le & \Theta_{A,B}+\arcsin |\omega| \le\frac{\pi}{4}.    
\end{eqnarray*}
The conclusion follows from Theorem \ref{th3}.  
\end{proof}
\end{corollary}

Next, we obtain the following result. 

\begin{corollary}\label{cor2}
Let $\,3/4 \le \alpha < 1\,$ and $f=h+\overline{g}\in\mathcal{H}$. If $\,h\in\mathcal{K}(\alpha)$
and $$\;\left|\frac{g'(z)}{h'(z)}\right|\le k\le\sin\left(\pi\left(\alpha-\frac{3}{4}\right)\right), \qquad z\in\mathbb{D},$$ then $f$ is sense-preserving, univalent, and uniformly starlike in $\mathbb{D}$. 

\begin{proof}
For $\,3/4<\alpha<1$, the result follows
from Corollary 2.1 by taking $A=1-2\alpha$ and $B=-1$. If $\alpha=3/4$, the bound gives $k=0$, and hence $g \equiv 0$. Since $h \in \mathcal K(3/4)$, we have $\,h'(z)\prec(1-z)^{-1/2}.$ Hence
$$|\arg h'(z)|<\frac{\pi}{4},\qquad z\in\mathbb{D}.$$
The analytic sector criterion now shows
that $h$ is uniformly starlike in
$\mathbb{D}$.
\end{proof}
\end{corollary}

\begin{remark}
Taking $g \equiv 0$ in Theorem \ref{th4} and in Corollary \ref{cor2}, we recover \cite[Theorem 3.2]{wisni} and \cite[Theorem 3.3]{wisni}, respectively.
\end{remark}

\medskip
\noindent
{\bf Example 2.2.}
Corollary \ref{cor2} provides a method for constructing uniformly starlike harmonic mappings. We illustrate its applications with the following examples.
\begin{itemize}
\item[(i)] Let $\,h(z)=\dfrac{4}{3}\left[1-(1-z)^{3/4}\right],$ then $h(z) \in \mathcal{K}(7/8).$ Choose $\,g'(z)=bz(1-z)^{-1/4}.$ Then $\,\omega(z)=g'(z)/h'(z)=bz.$ Integrating,
$$g(z)=b\left[
\frac{4}{3}\left(1-(1-z)^{3/4}\right)
-\frac{4}{7}\left(1-(1-z)^{7/4}\right)
\right].$$
Therefore
$$f(z)=\frac{4}{3}\left[1-(1-z)^{3/4}\right]+\overline{
b\left[\frac{4}{3}\left(1-(1-z)^{3/4}\right)
-\frac{4}{7}\left(1-(1-z)^{7/4}\right)
\right]}.$$
is uniformly starlike whenever $\,|b|\leq\sin\dfrac{\pi}{8}\approx0.38268.$
\item[(ii)] Let
$$h(z)=\frac{1-(1-z)^{2\alpha-1}}{2\alpha-1},\qquad \frac{3}{4}<\alpha<1.$$
Suppose that $a\in\mathbb{D}, \;N\geq1$, and 
$$\omega(z)=bz^N\frac{z-a}{1-\overline a z},
\qquad |b|\leq \sin\left(\pi\left(\alpha-\frac{3}{4}\right)\right).$$
Then $\,|\omega(z)|\leq|b|.$ Consider
$$g(z)=b\int_0^z
t^N\frac{t-a}{1-\overline a t}
(1-t)^{-2(1-\alpha)}\,dt,$$
then
$$f(z)=\frac{1-(1-z)^{2\alpha-1}}{2\alpha-1}
+\overline{
b\int_0^z
t^N\frac{t-a}{1-\overline a t}
(1-t)^{-2(1-\alpha)}\,dt}$$
is uniformly starlike whenever $|b|\leq \sin\left(\pi\left(\alpha-\dfrac{3}{4}\right)\right).$
\end{itemize}

\begin{theorem}\label{coef}
Let $f=h+\overline{g}$ be a harmonic mapping
of the form \eqref{intro1}. Suppose that
\begin{equation}\label{coeff1}
M(f):=\sum_{n=2}^{\infty}n|a_n|
+\sum_{n=1}^{\infty}n|b_n|
\leq\frac{1}{\sqrt{2}}.
\end{equation}
Then the following assertions hold.
\begin{itemize}
\item[(i)] The mapping $f$ is sense-preserving, univalent and uniformly starlike in $\mathbb{D}$.
\item[(ii)] For every $z\in\mathbb{D}$,
$$\qquad (1-|b_1|)|z|
-\frac{1}{2}\left(\frac{1}{\sqrt{2}}-|b_1|\right)|z|^2 \leq |f(z)| \leq (1+|b_1|)|z|+\frac{1}{2}\left(\frac{1}{\sqrt{2}}-|b_1|\right)|z|^2.$$
These bounds are sharp for the class of mappings satisfying inequality \eqref{coeff1}, for each given  $|b_1|\in[0,1/\sqrt{2}]$.
\end{itemize}

\begin{proof}
(i) \,For every $z\in\mathbb{D}$ and $|\lambda|=1$, the coefficient condition \eqref{coeff1} yields
\begin{eqnarray*}
|h'(z)+\lambda\overline{g'(z)}-1|
&\leq & |h'(z)-1|+|g'(z)|\\
&\leq & \sum_{n=2}^{\infty}n|a_n|
+\sum_{n=1}^{\infty}n|b_n|\\
&=& M(f)\leq\frac1{\sqrt2}.
\end{eqnarray*}
Since the disk $|w-1|\leq1/\sqrt2$ is contained in the sector $|\text{Arg}w|\leq\pi/4$, we obtain
$$|\text{Arg}(h'(z)
+\lambda\overline{g'(z)})|
\leq\frac{\pi}{4}.$$
The conclusion now follows from Theorem \ref{th3}.

\medskip
\noindent
(ii) Let $|z|=r<1$. Then  
\begin{eqnarray*}
|f(z)|& \le & (1+|b_1|)r+\sum_{n=2}^{\infty}(|a_n|+|b_n|)r^n \le (1+|b_1|)r+\frac{r^2}{2}\sum_{n=2}^{\infty}n(|a_n|+|b_n|)\\
&=& (1+|b_1|)r+\frac{r^2}{2}\bigl(M(f)-|b_1|\bigr) \le (1+|b_1|)r+\frac{r^2}{2}
\left(\frac{1}{\sqrt{2}}-|b_1|\right).
\end{eqnarray*}
Similarly, the reverse triangle inequality yields
$$|f(z)|\ge (1-|b_1|)r-
\frac{r^2}{2}\left(\frac{1}{\sqrt{2}}-|b_1|\right).$$
This proves assertion (ii). To show the sharpness of the growth bounds, assume that $c=1/\sqrt{2}$ and fix $b\in[0,c]$. Consider the harmonic mappings
$$f_b^\pm(z)=z\pm b\overline z
\pm\frac{c-b}{2}\overline z^{\,2}.$$
For both mappings, $\,M(f_b^\pm)=
c=1/\sqrt{2}.$ Therefore $f_b^\pm\in\mathcal{US}_H^*.$

For every real $r\in(0,1)$,
$$|f_b^+(r)|=(1+b)r+\frac{c-b}{2}r^2,$$
which gives equality in the upper bound. Similarly
$$|f_b^-(r)|=(1-b)r-\frac{c-b}{2}r^2,$$
which gives equality in the lower bound. 
\end{proof}
\end{theorem}

\begin{remark}
(i) Theorem \ref{coef} improve Theorem 2.2 of Ponnusamy \cite{prajapat}.

\medskip
\noindent
(ii) The coefficient condition in Theorem \ref{coef}(i) is sufficient but not necessary for uniform starlikeness. To see this, consider the affine harmonic mappings $\,f_b(z)=z+\overline{bz}, \; |b|<1.$ For distinct $z,\zeta\in\mathbb{D}$, setting $w=z-\zeta$, we obtain
$$\text{Re}\left\{
\frac{w-\overline{bw}}{w+\overline{bw}}
\right\}=\frac{(1-|b|^2)|w|^2}
{|w+\overline{bw}|^2}>0.$$
Thus $f_b$ is uniformly starlike in $\mathbb{D}$, whereas $M(f_b)=|b|$. In particular, choosing $1/\sqrt{2}<|b|<1$ shows that the converse of Theorem \ref{coef} does not hold.

This observation motivates the determination of the optimal coefficient bound and leads to the following problem:

\medskip
\noindent
\textbf{Open problem.}
Let $f\in\mathcal{H}$ be a harmonic mapping of the form \eqref{intro1}. Define
$$C_*=\sup\left\{c\geq0:
\sum_{n=2}^{\infty}n|a_n|
+\sum_{n=1}^{\infty}n|b_n|\leq c
\implies f\in\mathcal{US}_H^* \;
\text{for every} f\in\mathcal{H}
\right\}.$$
Determine the exact value of the constant $C_*$.

\medskip
The quadratic polynomial $f(z)=z+Az^2$ is uniformly starlike in $\mathbb{D}$ if and only if $|A|\leq \sqrt{3}/4$. Since $M(z+Az^2)=2|A|$ and analytic functions constitute a subclass of harmonic mappings, this sharp characterization implies that $C^* \leq \sqrt{3}/2$. Combining this upper bound with the established lower bound yields
$$\frac{1}{\sqrt{2}}\leq C^* \leq\frac{\sqrt{3}}{2}.$$
These estimates narrow the range of possible values of the optimal constant $C^*$ and provide a more precise formulation of the open problem.
\end{remark}

\begin{corollary}
Let $f=h+\overline{g}$ be a harmonic mapping
of the form \eqref{intro1}, with $|b_1|<1$. If
$$\sum_{n=2}^{\infty}n(|a_n|+|b_n|)
\leq\frac{1-|b_1|}{\sqrt2},$$
then the following assertions hold.
\begin{itemize}
\item[(i)] The mapping $f$ is sense-preserving, univalent, and uniformly starlike in $\mathbb{D}$.
\item[(ii)] For every $z\in\mathbb{D}$,
$$(1-|b_1|)|z|-\frac{1-|b_1|}{2\sqrt2}|z|^2
\leq |f(z)|\leq
(1+|b_1|)|z|+\frac{1-|b_1|}{2\sqrt2}|z|^2.$$
Both bounds are sharp for each fixed $|b_1| \in[0,1)$.
\end{itemize}

\begin{proof}
Let $|b_1|<1$ and consider the real-linear transformation
$$L(w)=\frac{w-\overline{b_1}\,\overline w}
{1-|b_1|^2}.$$
Since its Jacobian is positive, $L$ is invertible and orientation-preserving. Let $\,F=L\circ f=H+\overline G,$ where
$$H=\frac{h-\overline{b_1}g}{1-|b_1|^2},
\qquad G=\frac{g-b_1h}{1-|b_1|^2}.$$
Then $\,H'(0)=1$ and $\,G'(0)=0.$

For $n\ge2$, the coefficients of $F$ are given by
$$A_n=\frac{a_n-\overline{b_1}b_n}{1-|b_1|^2}, \qquad B_n=\frac{b_n-b_1a_n}{1-|b_1|^2}.$$
Consequently,
\begin{eqnarray*}
M(F)&=& \sum_{n=2}^{\infty}
n(|A_n|+|B_n|)\leq\frac{1+|b_1|}{1-|b_1|^2}
\sum_{n=2}^{\infty}n(|a_n|+|b_n|)\\
&=& \frac1{1-|b_1|}
\sum_{n=2}^{\infty}n(|a_n|+|b_n|)\leq\frac1{\sqrt2}.
\end{eqnarray*}
Thus, by Theorem \ref{coef}, $F$ is uniformly starlike in $\mathbb{D}.$

Finally, invertible orientation-preserving real-linear transformations preserve univalence, sense-preservation, and the starlikeness of arcs with respect to their prescribed centers. Since $f=L^{-1}\circ F$, it follows that $f$ is sense-preserving, univalent, and uniformly starlike in $\mathbb{D}$.

\medskip
\noindent
{(ii)} We omit the proof as it is similar to the proof of Theorem \ref{coef}(ii). 
\end{proof}
\end{corollary}

\medskip
We next determine sufficient radii of uniform starlikeness for the classes $\mathcal{K}_H^0$ and $\mathcal{S}^*_H$.

\begin{theorem}\label{th7}
The following assertions hold.
\begin{enumerate}
\item[(i)] Let $f=h+\overline{g}\in\mathcal{K}_H^0$ be of the form \eqref{intro1}. Then $f$ is uniformly starlike in the disk $|z|<r_0$, where $r_0\approx 0.12879$ is the unique root in $(0,1)$ of
$$\left(1+\frac{1}{\sqrt{2}}\right)(1-r)^3=1+r.$$

\item[(ii)] Let
$f=h+\overline{g}\in\mathcal{S}_H^{*0}$
be of the form \eqref{intro1}. Then $f$ is
uniformly starlike in the disk $|z|<r_1$, where $r_1\approx 0.08762$ is the unique root in $(0,1)$ of
$$\sqrt{2}(6r-5r^2+4r^3-r^4)=(1-r)^4.$$
\end{enumerate}
\end{theorem}

\begin{proof}
For $0<r<1$, consider the normalized harmonic mapping
$$F_r(z)=\frac{f(rz)}r
=z+\sum_{n=2}^{\infty}a_nr^{n-1}z^n
+\overline{\sum_{n=2}^{\infty}b_nr^{n-1}z^n}.$$
Let $\,f(r)=\sum_{n=2}^{\infty}
n(|a_n|+|b_n|)r^{n-1}.$ By Theorem \ref{coef}, it suffices to show that $\,M_f(r)\le 1/\sqrt{2}.$

\noindent
(i) If $f\in\mathcal{K}_H^0$, then
the following coefficient estimates hold for convex harmonic mappings (see \cite[Theorem 2, p.50]{duren}),
$$|a_n|\le\frac{n+1}{2},
\qquad |b_n|\le\frac{n-1}{2},
\qquad n\ge2.$$
Hence, $|a_n|+|b_n|\le n,\; n\ge2.$ It follows that
\begin{eqnarray*}
M_f(r) &\le & \sum_{n=2}^{\infty}n^2r^{n-1}=\frac{1+r}{(1-r)^3}-1=:\Psi(r).    
\end{eqnarray*}
The function $\Psi$ is strictly increasing
on $(0,1)$ with $\,\Psi(0)=0,\; \lim_{r\to1^-}\Psi(r)=+\infty.$ Hence there exists a unique $r_0\in(0,1)$ such that $\,\Psi(r_0)=1/\sqrt{2},$ or, equivalently,
$$\left(1+\frac{1}{\sqrt{2}}\right)(1-r_0)^3
=1+r_0.$$
Numerical computation yields $\,r_0 \approx 0.12879$. Therefore $M_f(r)\le 1/\sqrt{2}$ whenever
$0<r\le r_0$. Thus $F_r\in\mathcal{US}_H^{*0}$ for these values
of $r$, proving (i).

\medskip
\noindent
(ii) If $f\in\mathcal{S}_H^{*0}$, then
the following coefficient estimates hold for starlike harmonic mappings (see \cite[Section 6.7, p.107]{duren}),
$$|a_n|\le\frac{(n+1)(2n+1)}6,
\qquad |b_n|\le\frac{(n-1)(2n-1)}6,
\quad n\ge2.$$
Therefore, $\,|a_n|+|b_n| \le \dfrac{2n^2+1}{3},\qquad n\ge2.$ Therefore
\begin{eqnarray*}
M_f(r) &\le & \frac{1}{3}\sum_{n=2}^{\infty}
(2n^3+n)r^{n-1}\\
&=& \frac{1}{3}\left[\frac{2(1+4r+r^2)}{(1-r)^4}
+\frac{1}{(1-r)^2}-3\right]\\
&=&\frac{6r-5r^2+4r^3-r^4}{(1-r)^4}
=:\Psi_1(r).
\end{eqnarray*}
The function $\Psi_1$ is strictly
increasing on $(0,1)$. Moreover, $\Psi_1(0)=0,\; \lim_{r\to1^-}\Psi_1(r)=+\infty.$ Thus there exists a unique $r_1\in(0,1)$
satisfying $\,\Psi_1(r_1)=1/\sqrt{2},$ which is equivalent to
$$\sqrt{2}(6r_1-5r_1^2+4r_1^3-r_1^4)
=(1-r_1)^4.$$
Numerical computation gives $\,r_1\approx0.08762.$ Therefore $M_f(r)\le 1/\sqrt{2}$.  Hence $F_r\in\mathcal{US}_H^{*0}$, proving
(ii).
\end{proof}

By applying Theorem \ref{coef} and adapting the argument used in \cite[Theorem 5.1]{ponnu}, we obtain the following results, which generalize \cite[Theorem 5.1 and Corollary 5.3]{ponnu}. Since the proofs follow along similar lines, we omit the details.

\begin{theorem}\label{th8}
Let either $a,b\in(-1,\infty)$ with $ab>0$,
or $a,b\in\mathbb{C}\setminus\{0\}$
with $b=\overline a$. Suppose that
$c>0$, $\alpha\in\mathbb{C}$, and define
$$f_1(z)=z+\overline{\frac{\alpha}{2}
zF(a,b;c;z)}, \quad f_2(z)=z+\overline{\frac{\alpha}{2}(F(a,b;c;z)-1)},\quad f_3(z)=z+\overline{\frac{\alpha}{2}
\int_0^z F(a,b;c;t)\,dt}.$$
Then the following assertions hold.

\begin{itemize}
\item[(a)] If $c>\text{Re}(a+b)+1$
and
\begin{equation*}
|\alpha| \frac{\Gamma(c)\Gamma(c-a-b-1)}
{\Gamma(c-a)\Gamma(c-b)}
(ab+c-a-b-1) \leq\sqrt{2},
\end{equation*}
then $f_1\in\mathcal{US}_H^*$.
\item[(b)] If $c>\text{Re}(a+b)+1$
and
\begin{equation*}
ab|\alpha|\frac{\Gamma(c)\Gamma(c-a-b-1)}
{\Gamma(c-a)\Gamma(c-b)}\leq\sqrt{2},
\end{equation*}
then $f_2\in\mathcal{US}_H^*$.
\item[(c)] If $c>\text{Re}(a+b)$
and
\begin{equation*}
|\alpha|\frac{\Gamma(c)\Gamma(c-a-b)}
{\Gamma(c-a)\Gamma(c-b)}\leq\sqrt{2},
\end{equation*}
then $f_3\in\mathcal{US}_H^*$.
\end{itemize}
\end{theorem}

\begin{theorem}\label{th9}
Let $m$ be a positive integer, $c>0$, and $\alpha\in\mathbb{C}$. Define
$$\qquad F_1(z)=z+\overline{\frac{\alpha}{2}
\sum_{n=0}^{m}\binom{m}{n}
\frac{(m-n+1)_n}{(c)_n}z^{n+1}}, \;\; F_2(z)=z+\overline{\frac{\alpha}{2}\sum_{n=1}^{m}\binom{m}{n}
\frac{(m-n+1)_n}{(c)_n}z^n},$$
and
$$F_3(z)=z+\overline{
\frac{\alpha}{2}
\sum_{n=0}^{m}\binom{m}{n}
\frac{(m-n+1)_n}{(c)_n}
\frac{z^{n+1}}{n+1}}. \qquad \qquad \qquad \qquad \qquad \qquad \qquad \qquad $$
Then the following assertions hold.
\begin{itemize}
\item[(i)] \; If $|\alpha|\Gamma(c)\Gamma(c+2m-1)
(m^2+2m+c-1) \leq \sqrt{2}\,\Gamma(c+m)^2,$
then $F_1\in\mathcal{US}_H^*$.
\item[(ii)] \;If $\,m^2|\alpha|\Gamma(c)\Gamma(c+2m-1)\leq \sqrt{2}\,\Gamma(c+m)^2,$ then $F_2\in\mathcal{US}_H^*$.
\item[(iii)] \;If $\,|\alpha|\Gamma(c)\Gamma(c+2m)
\leq \sqrt{2}\,\Gamma(c+m)^2,$ then $F_3\in\mathcal{US}_H^*$.
\end{itemize}
\end{theorem}


\begin{thebibliography}{999}

\bibitem{clunie}
Clunie, J., Sheil-Small, T.: Harmonic univalent functions. Ann. Acad. Sci. Fenn. Ser. A I Math. \textbf{9}, 3--25 (1984)

\bibitem{duren}
Duren, P.L.: Harmonic Mappings in the Plane.
Cambridge Tracts in Mathematics, vol. 156.
Cambridge University Press, Cambridge (2004)

\bibitem{gangania}
Gangania, K.: Radius properties of harmonic mappings with fixed analytic part.
Monatsh. Math. \textbf{202}, 317--334 (2023)

\bibitem{ghaleb}
Ghaleb, H. Al-B. M., Ng, Z.C.: Geometric properties and univalency of harmonic functions generated by certain operators.
Complex Var. Elliptic Equ. 1--36 (2026)

\bibitem{ghosh}
Ghosh, N., Vasudevarao, A.: The radii of fully starlikeness and fully convexity of a harmonic operator. Monatsh Math. \textbf{188}, 653--666 (2019)

\bibitem{goodman1}
Goodman, A.W.: On uniformly starlike functions. J. Math. Anal. Appl. \textbf{155}, 364--370 (1991)

\bibitem{merkes}
Merkes, E., Salmassi, M.: Subclasses of uniformly starlike functions. Int. J. Math. Math. Sci. \textbf{15}, 449--454 (1992)

\bibitem{nagpal}
Nagpal, S., Ravichandran, V.: Fully starlike and fully convex harmonic mappings of order $\alpha$. Ann. Polon. Math. \textbf{108}, 85--107 (2013)

\bibitem{ponnu}
Ponnusamy, S., Kaliraj, A.S., Starkov, V.V.:
Absolutely convex, uniformly starlike and uniformly convex harmonic mappings.
Complex Var. Elliptic Equ. \textbf{61}, 1418--1433 (2016)

\bibitem{prajapat}
Ponnusamy, S., Prajapat, J.K., Kaliraj, A.S.: Uniformly starlike and uniformly convex harmonic mappings. J. Anal. \textbf{23}, 121--129 (2015)

\bibitem{ronning}
R{\o}nning, F.: Uniformly convex functions and a corresponding class of starlike functions. Proc. Amer. Math. Soc. \textbf{118}, 189--196 (1993)

\bibitem{suff}
Suffridge, T.J.: Some remarks on convex maps of the unit disk. Duke Math. J. \textbf{37}, 755--777 (1970)

\bibitem{temme}
Temme, N.M.: Special Functions: An Introduction to the Classical Functions of Mathematical Physics. Wiley, New York (1996)

\bibitem{wisni1}
Wi\'sniowska-Wajnryb, A.: On classes of uniformly starlike functions. Ann. Polon. Math. {\bf 108}(1), 11--19 (2013)

\bibitem{wisni}
Wi\'sniowska-Wajnryb, A.: On a simple sufficient condition for the uniform starlikeness. Bull. Malays. Math. Sci. Soc. \textbf{46}, Article 151 (2023)
\end{thebibliography}
\end{document}